\documentclass[11pt,a4paper]{article}
\usepackage[margin=23mm,top=22mm,bottom=23mm]{geometry}
\usepackage{fontspec}
\usepackage{amsmath,amssymb,amsthm}
\usepackage{enumitem,microtype,needspace}
\usepackage[unicode,hidelinks]{hyperref}
\hypersetup{pdftitle={LLP and WEP for reduced group C*-algebras},pdfauthor={Yafei Zhao, Zhe Dong, and Jicheng Tao},pdfsubject={LLP and WEP of C*-algebras, exactness and amenability of discrete groups}}
\newtheorem{thm}{Theorem}[section]
\newtheorem{lem}[thm]{Lemma}
\newtheorem{cor}[thm]{Corollary}
\theoremstyle{definition}
\newtheorem{defn}[thm]{Definition}
\theoremstyle{remark}
\newtheorem{rem}[thm]{Remark}
\theoremstyle{plain}
\numberwithin{equation}{section}
\newcommand{\minT}{\otimes_{\min}}
\newcommand{\maxT}{\otimes_{\max}}
\newcommand{\Free}{\mathbb F}
\newcommand{\Bop}{\mathcal B}
\newcommand{\CC}{\mathbb C}
\DeclareMathOperator{\id}{id}

\DeclareMathOperator{\tr}{tr}
\title{\bfseries LLP and WEP for reduced group $C^*$-algebras}
\author{Yafei Zhao, Zhe Dong\thanks{Corresponding author.}\hspace{0.7em}and Jicheng Tao}
\date{}

\begin{document}
\setlength{\abovedisplayskip}{8pt plus 2pt minus 3pt}
\setlength{\belowdisplayskip}{8pt plus 2pt minus 3pt}
\maketitle
\begin{abstract}
For a discrete group $\Gamma$, we show that $C_r^*(\Gamma)$ has the LLP if and only if $\Gamma$ is amenable.
It follows that the LLP and the WEP are equivalent for $C_r^*(\Gamma)$.
\end{abstract}



\section{Introduction}

Kirchberg characterized the weak expectation property (WEP) and the local lifting property (LLP) in terms of tensor norms.
Let \(\Free_\infty\) be the free group on countably many generators and \(C^*(\Free_\infty)\) its full group \(C^*\)-algebra.
By Corollary~3.17 in~\cite{ozawa}, for every \(C^*\)-algebra \(A\) we have
\[
\begin{aligned}
 A\text{ has the WEP}
 &\iff A\minT C^*(\Free_\infty)=A\maxT C^*(\Free_\infty),\\
 A\text{ has the LLP}
 &\iff A\minT\Bop(\ell^2)=A\maxT\Bop(\ell^2).
\end{aligned}
\]
By Kirchberg's tensor product theorem (Theorem~3.14 in~\cite{ozawa}),
\[
 \Bop(\ell^2)\minT C^*(\Free_\infty)
 =\Bop(\ell^2)\maxT C^*(\Free_\infty).
\]
Thus \(\Bop(\ell^2)\) has the WEP and \(C^*(\Free_\infty)\) has the LLP.

Neither property implies the other. By a result of Junge and Pisier (Corollary~3.1 in~\cite{jp}),
\[
 \Bop(\ell^2)\minT\Bop(\ell^2)\ne\Bop(\ell^2)\maxT\Bop(\ell^2),
\]
so \(\Bop(\ell^2)\) fails the LLP.
Conversely, \(C^*(\Free_\infty)\) has the LLP but fails the WEP.
Indeed, by the first characterization and Theorem~1.1 in~\cite{ozawa}, the WEP for \(C^*(\Free_\infty)\) is equivalent to an affirmative answer to Connes' embedding problem.
Ji, Natarajan, Vidick, Wright and Yuen answered that problem negatively in their work on \(\mathrm{MIP}^*=\mathrm{RE}\) (see Theorem~12.10 and Section~1.3 in~\cite{jnvwy}).

Now let \(\Gamma\) be a discrete group. In the proof of Theorem~4.2 in~\cite{lance}, Lance showed that if the reduced group \(C^*\)-algebra \(C_r^*(\Gamma)\) has the WEP, then \(\Gamma\) is amenable.
By the same theorem, \(C_r^*(\Gamma)\) is then nuclear and hence has the LLP.
Pisier asked whether the converse holds (Question~7 in~\cite{pisier-tensor}).

\begin{quote}
\itshape If \(C_r^*(\Gamma)\) has the LLP, must it have the WEP?
\end{quote}

We answer this question affirmatively. In Theorem~\ref{thm:group} we prove that \(C_r^*(\Gamma)\) has the LLP if and only if \(\Gamma\) is amenable.

In Section~\ref{sec:prelim} we recall the definitions of the LLP and the WEP and prove the auxiliary lemmas.
In Section~\ref{sec:nuclear} we show that \(L(\Free_2)\) and \(C_r^*(\Free_2)\) each detect nuclearity.
We use the former criterion to prove that a \(C^*\)-algebra is nuclear if and only if it is exact and has the LLP.
In Section~\ref{sec:groups} we prove that \(C_r^*(\Gamma)\) is exact whenever it has the LLP.
It follows from Theorem~\ref{thm:nuclear} that \(C_r^*(\Gamma)\) is then nuclear and hence has the WEP. This proves the equivalence of the LLP and the WEP for \(C_r^*(\Gamma)\).

\section{Preliminaries}\label{sec:prelim}

For \(C^*\)-algebras \(A\) and \(D\), we write \(A\odot D\) for their algebraic tensor product.
The identity \(A\minT D=A\maxT D\) means that the minimal and maximal \(C^*\)-tensor norms coincide on \(A\odot D\).
We denote by \(A^{**}\) the bidual of \(A\) with its canonical von Neumann algebra structure.
For \(B\subseteq\Bop(H)\), we write \(B'\) for its commutant in \(\Bop(H)\) and \(W^*(B)\) for the von Neumann algebra generated by \(B\).
The universal representation of \(A\) is faithful and nondegenerate, even when \(A\) is nonunital.
In this representation the bicommutant \(A''=(A')'\) is canonically isomorphic to \(A^{**}\).

We use the abbreviation ucp for unital completely positive maps. An operator system in a unital \(C^*\)-algebra is a norm-closed self-adjoint linear subspace containing the identity.

\begin{defn}[Definition~3.5 in~\cite{ozawa}]\label{defn:llp}
A unital \(C^*\)-algebra \(A\) has the \emph{local lifting property} (LLP) if every ucp map \(\varphi:A\to D/J\) lifts locally, for every unital \(C^*\)-algebra \(D\) and every proper closed two-sided ideal \(J\) of \(D\).
That is, for each finite-dimensional operator system \(E\subseteq A\) there exists a ucp map \(\psi:E\to D\) such that \(q\psi=\varphi|_E\), where \(q:D\to D/J\) is the quotient map.
\end{defn}

\begin{defn}[Definition~3.1 in~\cite{ozawa}]\label{defn:wep}
A unital \(C^*\)-algebra \(A\) has the \emph{weak expectation property} (WEP) if, for some faithful unital representation \(A\subseteq\Bop(H)\), there is a ucp map \(\Phi:\Bop(H)\to A^{**}\) whose restriction to \(A\) is the canonical inclusion \(A\hookrightarrow A^{**}\).
\end{defn}

By Arveson's extension theorem, the WEP does not depend on the choice of faithful unital representation in Definition~\ref{defn:wep}.
For a nonunital \(C^*\)-algebra \(A\), we write \(\widetilde A=A\oplus\CC\) for its unitization, with the usual product.
Then \(\widetilde A\) is a unital \(C^*\)-algebra, and we apply both definitions to \(\widetilde A\).
The tensor norm characterizations in the introduction remain valid for \(A\).
Indeed, the split exact sequence \(0\to A\to\widetilde A\to\CC\to0\) remains exact after tensoring with any \(C^*\)-algebra \(D\) in either tensor norm.
For the minimal tensor product this follows from the splitting and for the maximal tensor product from Proposition~7.15 in~\cite{pisier-tensor}.
The canonical map \(\widetilde A\maxT D\to\widetilde A\minT D\) induces the identity on the quotient \(D\).
Its kernel therefore coincides with that of the canonical map \(A\maxT D\to A\minT D\).

A \(C^*\)-algebra \(A\) is \emph{nuclear} if \(A\minT D=A\maxT D\) for every \(C^*\)-algebra \(D\).
It is \emph{exact} if the functor \(D\mapsto A\minT D\) preserves short exact sequences of \(C^*\)-algebras.
Every nuclear \(C^*\)-algebra is exact and has both the LLP and the WEP.

\begin{lem}\label{lem:pair}
We assume that \(A\subseteq\Bop(H)\) and \(C\subseteq D\) are unital inclusions of \(C^*\)-algebras.
We identify \(C\) with its image under a faithful unital representation on \(K\).
If \(A\minT D=A\maxT D\), then for every ucp map \(\theta:D\to A'\) the restriction \(\theta|_C\) extends to a ucp map \(\psi:\Bop(K)\to A'\).
\end{lem}
\begin{proof}
Since \(A\) and \(A'\) commute, multiplication defines a unital \(*\)-representation
\(\mu:A\maxT A'\to\Bop(H)\).
By Corollary~4.18 in~\cite{pisier-tensor}, the map
\(\id_A\otimes\theta:A\maxT D\to A\maxT A'\) is ucp.
Using the equality of the two tensor norms, we obtain a ucp map
\[
 u=\mu\circ(\id_A\otimes\theta):A\minT D\longrightarrow\Bop(H),
 \qquad u(a\otimes d)=a\theta(d).
\]
By injectivity of the minimal tensor product, \(A\minT C\) is a unital \(C^*\)-subalgebra of both \(A\minT D\) and \(A\minT\Bop(K)\).
By Arveson's extension theorem, \(u|_{A\minT C}\) extends to a ucp map
\(\widetilde u:A\minT\Bop(K)\to\Bop(H)\).

We set \(\psi(T)=\widetilde u(1\otimes T)\) for \(T\in\Bop(K)\).
Then \(\psi\) is ucp and \(\psi(c)=\theta(c)\) for \(c\in C\).
To check its range, we note that \(\widetilde u(a\otimes1)=a\) for every \(a\in A\).
Thus the restriction of \(\widetilde u\) to \(A\otimes1\) is a \(*\)-homomorphism, so \(A\otimes1\) lies in its multiplicative domain~\cite{ozawa}.
For \(a\in A\) and \(T\in\Bop(K)\) we have
\[
 a\psi(T)=\widetilde u\big((a\otimes1)(1\otimes T)\big)
 =\widetilde u\big((1\otimes T)(a\otimes1)\big)=\psi(T)a.
\]
Hence \(\psi(T)\in A'\) for every \(T\in\Bop(K)\).
\end{proof}

\paragraph{Traces and ultraproducts.}
Here \(P\) denotes a von Neumann algebra with a faithful normal tracial state \(\tau\).
We denote by \(L^2(P,\tau)\) the completion of \(P\) in the norm \(\|x\|_2=\tau(x^*x)^{1/2}\).
We write \(L^2(P)\) when the trace is clear from the context.
We denote by \(\tr_d\) the normalized trace on \(M_d=M_d(\CC)\). On \(M_d(P)=M_d\mathbin{\overline{\otimes}}P\) we use the product trace \(\tr_d\otimes\tau\). For a unital von Neumann subalgebra \(N\subseteq P\), we write \(E_N:P\to N\) for the trace-preserving conditional expectation (Proposition~11.21 in~\cite{pisier-tensor}).

Throughout the paper, \(\omega\) denotes a fixed free ultrafilter on \(\mathbb N\).
For a sequence \((d_j)_{j\ge1}\) of positive integers, the tracial ultraproduct of the matrix algebras \(M_{d_j}\) is the finite von Neumann algebra
\[
 \prod_\omega M_{d_j}=
 \left(\prod_j M_{d_j}\right)\Big/
 \left\{(x_j)\in\prod_j M_{d_j}:\lim_{j\to\omega}\|x_j\|_2=0\right\}.
\]
Here \(\prod_j M_{d_j}\) denotes the \(C^*\)-algebra of sequences bounded in operator norm. The canonical trace of \([x_j]_\omega\) is \(\lim_{j\to\omega}\tr_{d_j}(x_j)\).

If \(\mathcal A\) is a weakly dense unital \(*\)-subalgebra of \(P\), then every \(b\in M_m(P)_+\) is an \(L^2\)-limit of elements of the form \(a^*a\) with \(a\in M_m(\mathcal A)\).
Indeed, by Kaplansky's density theorem there exists a uniformly bounded sequence \((a_j)\) in \(M_m(\mathcal A)\) such that \(\|a_j-b^{1/2}\|_2\to0\). It follows that \(\|a_j^*a_j-b\|_2\to0\).

\paragraph{Discrete groups.}
For a discrete group \(\Gamma\), we denote by \(\lambda\) its left regular representation on \(\ell^2(\Gamma)\), given by
\[
 \lambda_g\delta_x=\delta_{gx},\qquad g,x\in\Gamma.
\]
We identify the complex group algebra \(\CC[\Gamma]\) with the linear span of \(\{\lambda_g:g\in\Gamma\}\) in \(\Bop(\ell^2(\Gamma))\).
Its norm closure is the reduced group \(C^*\)-algebra \(C_r^*(\Gamma)\) and its weak operator closure is the group von Neumann algebra \(L(\Gamma)\).
The canonical trace on \(L(\Gamma)\) is given by
\[
 \tau(x)=\langle x\delta_e,\delta_e\rangle,\qquad x\in L(\Gamma),
\]
where \(e\) is the identity of \(\Gamma\). We call \(\Gamma\) exact if \(C_r^*(\Gamma)\) is exact.

If \(H\) is a subgroup of \(\Gamma\), the restriction of the left regular representation of \(\Gamma\) to \(H\) is a direct sum of copies of the left regular representation of \(H\), one for each right coset \(Ht\).
Hence we have the canonical inclusions
\[
 C_r^*(H)\subseteq C_r^*(\Gamma),\qquad L(H)\subseteq L(\Gamma).
\]

\paragraph{Free groups.}
For a finite set \(S\), we write \(\Free(S)\) for the free group on \(S\). When \(|S|=n\), we also write \(\Free_n\) for \(\Free(S)\).
We denote by \(|w|\) the reduced word length of \(w\in\Free(S)\). For a family \(v=(v_s)_{s\in S}\) of unitaries in a unital \(C^*\)-algebra, we set \(v_{s^{-1}}=v_s^*\) for \(s\in S\). For a reduced word \(w=t_1\cdots t_k\) with \(t_i\in S\cup S^{-1}\), we write
\[
 w(v)=v_{t_1}\cdots v_{t_k}.
\]
We set \(e(v)=1\).

For every integer \(r\ge1\), there exist an integer \(d\ge1\) and a family \(W=(W_s)_{s\in S}\) of unitaries in \(M_d\) such that
\begin{equation}\label{eq:finite-free}
 \tr_d(w(W))=0\qquad(1\le |w|\le r).
\end{equation}
Since \(S\) is finite, there are only finitely many \(w\in\Free(S)\) with \(1\le |w|\le r\). By residual finiteness of \(\Free(S)\) (Theorem~2.3.1 in~\cite{cc}), there is a finite quotient \(q:\Free(S)\to G\) such that \(q(w)\ne e_G\) for all such \(w\). With \(\lambda_G\) denoting the left regular representation of \(G\), we take \(d=|G|\) and \(W_s=\lambda_G(q(s))\) for \(s\in S\). For \(1\le |w|\le r\), left multiplication by \(q(w)\) has no fixed points on \(G\). Hence
\[
 \tr_d(w(W))=\tr_d(\lambda_G(q(w)))=0.
\]

For contractions \(T_s\in\Bop(H)\), we set \(T_e=I\), \(T_{s^{-1}}=T_s^*\) and \(T_w=T_{t_1}\cdots T_{t_k}\) for a reduced word \(w=t_1\cdots t_k\). The function \(w\mapsto T_w\) is positive definite, that is,
\begin{equation}\label{eq:pd}
 [T_{w_i^{-1}w_j}]_{i,j=1}^d\ge0\qquad(w_1,\ldots,w_d\in\Free(S)).
\end{equation}
Indeed, the restriction to each cyclic factor is positive definite by the unitary dilation theorem for contractions. The assertion follows from Bożejko's free product theorem (Theorem~7.1 in~\cite{bozejko}).

\begin{lem}\label{lem:interpolate}
We assume that \(M\subseteq\Bop(H)\) is a von Neumann algebra containing \(I_H\) and that \(s_1,\ldots,s_n\) freely generate \(\Free_n\). If \(y_1,\ldots,y_n\in M\) satisfy \(\|\sum_i y_i\otimes\overline{y_i}\|_{\min}\le1\), there exists a normal ucp map
\[
 \Phi:L(\Free_n)\longrightarrow M,\qquad \Phi(\lambda_{s_i})=y_i/2 .
\]
Here \(\overline y\) acts on the conjugate Hilbert space \(\overline H\) by \(\overline y\,\overline\xi=\overline{y\xi}\).
\end{lem}
\begin{proof}
Let \(S=\{s_1,\ldots,s_n\}\) and put \(T_{s_i}=y_i/2\) for \(1\le i\le n\).
For \(w\in\Free_n\) we define \(T_w\in M\) by the convention preceding \eqref{eq:pd}.
Then
\[
 \mathcal T=\sum_{t\in S\cup S^{-1}}T_t\otimes\overline{T_t}
 =\tfrac14(X+X^*),\qquad X=\sum_i y_i\otimes\overline{y_i},\qquad
 \|\mathcal T\|\le\tfrac12.
\]
For \(B\in\Bop(H)\) and \(\xi,\eta\in H\), we have
\[
 \langle(B\otimes\overline B)(\xi\otimes\overline\xi),\eta\otimes\overline\eta\rangle
 =\langle B\xi,\eta\rangle\,\overline{\langle B\xi,\eta\rangle}
 =|\langle B\xi,\eta\rangle|^2.
\]
Thus for unit vectors \(\xi,\eta\in H\) and \(k\ge1\), expanding \(\mathcal T^k\) we obtain
\[
 \langle\mathcal T^k(\xi\otimes\overline\xi),\eta\otimes\overline\eta\rangle =\sum_{t_1,\ldots,t_k\in S\cup S^{-1}} |\langle T_{t_1}\cdots T_{t_k}\xi,\eta\rangle|^2.
\]
Restricting the sum to reduced words, we obtain
\[
 \sum_{|w|=k}|\langle T_w\xi,\eta\rangle|^2 \le\langle\mathcal T^k(\xi\otimes\overline\xi),\eta\otimes\overline\eta\rangle \le\|\mathcal T\|^k\le 2^{-k}.
\]
Taking \(k=1\) shows that each \(T_s\) is a contraction.

We define a linear map \(\Phi:\CC[\Free_n]\to M\) by \(\Phi(\lambda_w)=T_w\).
For \(m\ge1\) write \(\Phi_m=\id_{M_m}\otimes\Phi\).
For a nonzero row \(Y\in M_{1,m}(\CC[\Free_n])\), let \(w_1,\ldots,w_d\) be the group elements occurring in its entries and let \(C\in M_{d,m}(\CC)\) be the matrix of their coefficients.
Then \(Y=[\lambda_{w_1}\ \cdots\ \lambda_{w_d}]C\), so by \eqref{eq:pd},
\[
 \Phi_m(Y^*Y)=C^*[T_{w_i^{-1}w_j}]_{i,j=1}^d C\ge0.
\]
For \(Z\in M_m(\CC[\Free_n])\) with rows \(Y_1,\ldots,Y_m\), we therefore have
\[
 \Phi_m(Z^*Z)=\sum_{j=1}^m\Phi_m(Y_j^*Y_j)\ge0.
\]

To extend \(\Phi\) to \(L(\Free_n)\), we estimate
\(\|\Phi(x)\|\) in terms of \(\|x\|_2\).
Summing over \(k\ge1\) and using \(T_e=I\), we obtain
\[
 \sum_{w\in\Free_n}|\langle T_w\xi,\eta\rangle|^2
 \le 1+\sum_{k=1}^{\infty}2^{-k}=2
\]
for all unit vectors \(\xi,\eta\in H\).
For the canonical trace on \(L(\Free_n)\) we have
\(\tau(\lambda_u^*\lambda_w)=\delta_{u,w}\).
Consequently, for \(x=\sum_w c_w\lambda_w\in\CC[\Free_n]\),
\[
 \|x\|_2^2=\tau(x^*x)=\sum_w|c_w|^2.
\]
By the Cauchy--Schwarz inequality,
\[
 |\langle\Phi(x)\xi,\eta\rangle| =\left|\sum_w c_w\langle T_w\xi,\eta\rangle\right| \le \left(\sum_w|c_w|^2\right)^{1/2} \left(\sum_w|\langle T_w\xi,\eta\rangle|^2\right)^{1/2} \le \sqrt2\,\|x\|_2.
\]
Taking the supremum over all unit vectors \(\xi,\eta\in H\), we obtain
\[
 \|\Phi(x)\|\le\sqrt2\,\|x\|_2.
\]
By \(L^2\)-density of \(\CC[\Free_n]\) in \(L(\Free_n)\), the map \(\Phi\) extends uniquely to a linear map from \(L(\Free_n)\) into \(M\) satisfying the same estimate.

For fixed \(m\ge1\) and \(X=[x_{ij}]\in M_m(L(\Free_n))\), the Cauchy--Schwarz inequality and the normalized matrix trace imply
\[
 \|\Phi_m(X)\|\le\left(\sum_{i,j}\|\Phi(x_{ij})\|^2\right)^{1/2}
 \le\left(2\sum_{i,j}\|x_{ij}\|_2^2\right)^{1/2}
 =\sqrt{2m}\,\|X\|_2.
\]
By the approximation of positive elements by squares in \emph{Traces and ultraproducts}, for each \(b\in M_m(L(\Free_n))_+\) there are \(Z_j\in M_m(\CC[\Free_n])\) with \(\|Z_j^*Z_j-b\|_2\to0\).
Thus \(\|\Phi_m(Z_j^*Z_j)-\Phi_m(b)\|\to0\).
Since \(\Phi_m(Z_j^*Z_j)\ge0\) for every \(j\), we have \(\Phi_m(b)\ge0\).
Thus \(\Phi\) is completely positive. It is unital since \(\Phi(1)=T_e=I\).

If \(0\le x_\alpha\uparrow x\) in \(L(\Free_n)\), then \(\|x-x_\alpha\|_2\to0\).
It follows that \(\Phi(x_\alpha)\uparrow\Phi(x)\), with convergence in operator norm.
Hence \(\Phi\) is normal. By construction, \(\Phi(\lambda_{s_i})=T_{s_i}=y_i/2\) for \(1\le i\le n\).
\end{proof}

\paragraph{Injectivity of the commutant.}
A von Neumann algebra \(M\subseteq\Bop(H)\) is \emph{injective} if there exists a norm-one projection from \(\Bop(H)\) onto \(M\).
By Proposition~8.5 in~\cite{pisier-tensor}, \(M\) is injective if and only if its commutant \(M'\) is injective.
By the Choi--Effros theorem (Theorem~3 in~\cite{ce}), a \(C^*\)-algebra \(A\) is nuclear if and only if \(A^{**}\) is injective.

We recall Pisier's criterion for injectivity (Theorem~2.9 in~\cite{pisier-oh}) in the form used in the proof of Theorem~10 in~\cite{pisier-sim}.
To prove that a von Neumann algebra \(M\subseteq\Bop(H)\) is injective, it suffices to find a constant \(\kappa>0\) with the following property.
For every \(n\ge1\) and every \(y_1,\ldots,y_n\in M\) with \(\|\sum_i y_i\otimes\overline{y_i}\|_{\min}\le1\), there exist \(a_i,b_i\in M\) such that
\begin{equation}\label{eq:criterion}
 y_i=a_i+b_i\quad(1\le i\le n),\qquad
 \sum_i a_i^*a_i\le\kappa^2 I,\qquad \sum_i b_i b_i^*\le\kappa^2 I .
\end{equation}

\section{Exactness, the LLP and nuclearity for \texorpdfstring{\(C^*\)}{C*}-algebras}\label{sec:nuclear}

A \(C^*\)-algebra \(A\) is nuclear if the minimal and maximal tensor norms agree on \(A\odot D\) for every \(C^*\)-algebra \(D\). We show that it suffices to take \(D=L(\Free_2)\) or \(D=C_r^*(\Free_2)\).

\begin{thm}\label{thm:factor}
For a \(C^*\)-algebra \(A\), the following conditions are equivalent.
\begin{enumerate}[label=\textup{(\roman*)},leftmargin=2.25em,nosep,topsep=4pt]
\item \(A\) is nuclear.
\item \(A\minT L(\Free_2)=A\maxT L(\Free_2)\).
\item \(A\minT C_r^*(\Free_2)=A\maxT C_r^*(\Free_2)\).
\end{enumerate}
\end{thm}
\begin{proof}
By the definition of nuclearity, \textup{(i)} implies both \textup{(ii)} and \textup{(iii)}.
Conversely, suppose that \(A\minT D=A\maxT D\) for \(D=L(\Free_2)\) or \(D=C_r^*(\Free_2)\).

The case \(A=0\) is immediate.
If \(A\) is nonunital, the unitization argument in Section~\ref{sec:prelim} shows that the assumed equality of tensor norms remains valid after replacing \(A\) by \(\widetilde A\).
The same argument for arbitrary tensor factors shows that nuclearity of \(\widetilde A\) implies nuclearity of \(A\).
We may therefore assume that \(A\) is unital.

We represent \(A\) universally on \(H\), so that \(A''\cong A^{**}\).
By the Choi--Effros theorem recalled in Section~\ref{sec:prelim}, \(A\) is nuclear if and only if \(A''\) is injective.
Since injectivity passes to the commutant, it suffices to prove that \(A'\) is injective.
For \(n\ge1\) we take \(y_1,\ldots,y_n\in A'\) with
\(\|\sum_i y_i\otimes\overline{y_i}\|_{\min}\le1\).
We shall verify \eqref{eq:criterion} for \(M=A'\) with \(\kappa=2\).

Let \(a,b\) be the free generators of \(\Free_2\) and put \(s_i=a^iba^{-i}\) for \(1\le i\le n\).
The \(s_i\) freely generate a subgroup \(G\cong\Free_n\).
Indeed, grouping consecutive powers of the same generator in a nonempty reduced word, we have
\[
 s_{i_1}^{m_1}\cdots s_{i_k}^{m_k}
 =a^{i_1}b^{m_1}\left(\prod_{j=2}^k a^{i_j-i_{j-1}}b^{m_j}\right)a^{-i_k}.
\]
Since the \(m_j\) are nonzero and adjacent indices are distinct, the right-hand side is a nonempty reduced word in \(a\) and \(b\).
Since \(G\) is a subgroup of \(\Free_2\), the canonical inclusions described in Section~\ref{sec:prelim} identify \(C_r^*(G)\) with a subalgebra of \(D\) and \(L(G)\) with a von Neumann subalgebra of \(L(\Free_2)\).
Since \(L(G)\cong L(\Free_n)\), Lemma~\ref{lem:interpolate} provides a normal ucp map
\[
 \Phi:L(G)\longrightarrow A',\qquad \Phi(\lambda_{s_i})=y_i/2.
\]
We denote by \(E:L(\Free_2)\to L(G)\) the trace-preserving conditional expectation.
Since \(C_r^*(G)\subseteq D\) and \(E\) fixes \(L(G)\) pointwise, the ucp map \(\theta=(\Phi\circ E)|_D:D\to A'\) satisfies \(\theta(\lambda_{s_i})=y_i/2\).
We now represent \(C_r^*(G)\) on \(\ell^2(G)\) by the left regular representation of \(G\).
By Lemma~\ref{lem:pair}, the restriction of \(\theta\) to \(C_r^*(G)\) extends to a ucp map
\[
 \psi:\Bop(\ell^2(G))\longrightarrow A',\qquad
 \psi(\lambda_{s_i})=y_i/2 .
\]

This extension allows us to use projections in \(\Bop(\ell^2(G))\) to decompose the generators as in the proof of Proposition~1.1(2) in~\cite{hp}.
We denote by \(P_i^+\) and \(P_i^-\) the orthogonal projections onto the closed spans of the vectors \(\delta_g\) for which the reduced word of \(g\) starts with \(s_i\) and \(s_i^{-1}\), respectively.
The empty word belongs to neither set.
Left multiplication by \(s_i\) maps the words that do not start with \(s_i^{-1}\) bijectively onto those that start with \(s_i\).
Thus
\[
 \lambda_{s_i}(I-P_i^-)=P_i^+\lambda_{s_i}.
\]
It follows that
\[
 \lambda_{s_i}=u_i+v_i,\qquad
 u_i=P_i^+\lambda_{s_i},\qquad v_i=\lambda_{s_i}P_i^- .
\]
The projections \(P_i^+\) are pairwise orthogonal, as are the \(P_i^-\).
By unitarity of \(\lambda_{s_i}\) we have
\[
 \sum_i u_i u_i^*=\sum_i P_i^+\le I,\qquad
 \sum_i v_i^*v_i=\sum_i P_i^-\le I .
\]

We set \(a_i=2\psi(v_i)\) and \(b_i=2\psi(u_i)\).
Then \(a_i,b_i\in A'\) and \(a_i+b_i=2\psi(\lambda_{s_i})=y_i\).
Applying the Schwarz inequality for \(\psi\) to \(v_i\) and \(u_i^*\), respectively, we obtain
\[
 \begin{aligned}
 \sum_i a_i^*a_i
 &=4\sum_i\psi(v_i)^*\psi(v_i)
 \le4\psi\left(\sum_i v_i^*v_i\right)\le4I_H,\\
 \sum_i b_i b_i^*
 &=4\sum_i\psi(u_i)\psi(u_i)^*
 \le4\psi\left(\sum_i u_i u_i^*\right)\le4I_H .
 \end{aligned}
\]
Thus \eqref{eq:criterion} holds with \(\kappa=2\) independently of \(n\) and of the family \((y_i)\).
Hence \(A'\) is injective. By Proposition~8.5 in~\cite{pisier-tensor}, \(A''\cong A^{**}\) is injective.
It follows from Theorem~3 in~\cite{ce} that \(A\) is nuclear.
\end{proof}

\begin{thm}\label{thm:nuclear}
For a \(C^*\)-algebra \(A\), \(A\) is nuclear if and only if it is exact and has the LLP.
\end{thm}
\begin{proof}
As noted in Section~\ref{sec:prelim}, every nuclear \(C^*\)-algebra is exact and has the LLP.
Conversely, we assume that \(A\) is exact and has the LLP.
By \(\textup{(ii)}\Rightarrow\textup{(i)}\) of Theorem~\ref{thm:factor}, it suffices to prove that the two tensor norms coincide on \(A\odot L(\Free_2)\).

As noted by Ozawa~\cite{ozawa}, \(L(\Free_2)\) has the QWEP.
This means that there is a surjective \(*\)-homomorphism \(q:W\to L(\Free_2)\) from a \(C^*\)-algebra \(W\) with the WEP.
If \(W\) is nonunital, we replace it by its unitization and extend \(q\) by sending the adjoined unit to \(1\in L(\Free_2)\).
The unitization has the WEP by the convention in Section~\ref{sec:prelim}.

If \(A\) is unital, we apply Corollary~3.17(i) in~\cite{ozawa} to \(A\) and \(W\).
If \(A\) is nonunital, its unitization \(\widetilde A\) has the LLP by the convention in Section~\ref{sec:prelim}.
We then apply the corollary to \(\widetilde A\) and \(W\) and restrict the resulting equality of tensor norms to \(A\odot W\) by the unitization argument in Section~\ref{sec:prelim}.
In either case, we obtain
\[
 A\minT W=A\maxT W .
\]

Let \(J=\ker q\). By exactness of \(A\), the kernel of \(\id_A\otimes q\) on \(A\minT W\) is the closure of \(A\odot J\).
The same holds for \(A\maxT W\) by Proposition~7.15 in~\cite{pisier-tensor}.
Since the two norms agree on \(A\odot W\), these closures coincide.
The ranges of both maps are closed and contain \(A\odot L(\Free_2)\), which is dense in both \(A\minT L(\Free_2)\) and \(A\maxT L(\Free_2)\).
Thus both maps are surjective.
Taking the quotient by the common kernel, we obtain
\[
 A\minT L(\Free_2)=A\maxT L(\Free_2).
\]
Hence \(A\) is nuclear by \(\textup{(ii)}\Rightarrow\textup{(i)}\) of Theorem~\ref{thm:factor}.
\end{proof}

\section{The LLP and the WEP for reduced group \texorpdfstring{\(C^*\)}{C*}-algebras}\label{sec:groups}

By Theorem~\ref{thm:nuclear}, the key step in proving the equivalence of the LLP and the WEP for \(C_r^*(\Gamma)\) is to show that the LLP implies exactness.
We argue by contraposition.
For a nonexact group \(\Gamma\), we construct a tensor whose minimal norm is at most \(3\) and whose maximal norm is at least \(4\).
The upper bound follows from the norm estimate in Lemma~\ref{lem:shifts}.
For the lower bound we use the map in Lemma~\ref{lem:schur}. Its construction relies on the orthogonality that follows from the vanishing traces in Lemma~\ref{lem:shifts}.

For operators \(X_1,\ldots,X_n\) on a Hilbert space, we write
\[
 \|(X_i)\|_{R\cap C}
 =\max\left\{\left\|\sum_i X_i^*X_i\right\|^{1/2},
              \left\|\sum_i X_i X_i^*\right\|^{1/2}\right\}.
\]
The first term is the column norm of \((X_i)\) and the second is its row norm.

\begin{lem}\label{lem:shifts}
If \(x_1,\ldots,x_n\in M_h\) satisfy \(\|(x_i)\|_{R\cap C}\le1\), then for every integer \(r\ge1\) there exist \(N\ge1\) and an \(n\)-tuple \(U=(U_1,\ldots,U_n)\) of unitaries in \(M_N\) such that
\[
 \left\|\sum_{i=1}^n x_i\otimes U_i\right\|\le3,\qquad
 \tr_N(w(U))=0\quad(1\le |w|\le r).
\]
\end{lem}
\begin{proof}
We denote the free generators of \(\Free_n\) by \(s_1,\ldots,s_n\).
By \eqref{eq:finite-free}, there exist an integer \(d\ge1\) and an \(n\)-tuple \(W=(W_1,\ldots,W_n)\) of unitaries in \(M_d\) such that
\[
 \tr_d(w(W))=0\qquad(1\le |w|\le r).
\]
We set \(B_i=x_i\otimes W_i\in M_{hd}\). Since the \(W_i\) are unitaries,
\[
 \sum_i B_i^*B_i=\left(\sum_i x_i^*x_i\right)\otimes I_d,\qquad
 \sum_i B_iB_i^*=\left(\sum_i x_ix_i^*\right)\otimes I_d.
\]
Thus \(\|(B_i)\|_{R\cap C}=\|(x_i)\|_{R\cap C}\le1\).

Since \(M_{hd}\) is unital and exact, we may apply Theorem~9.2 in~\cite{ht} to the finitely supported function \(f:\Free_n\to M_{hd}\) given by \(f(s_i)=B_i\) and \(f(s)=0\) elsewhere.
Thus there exist unitary representations \(\pi_k\) of \(\Free_n\) on \(\CC^k\) such that
\[
 \lim_{k\to\infty}\left\|\sum_i B_i\otimes\pi_k(s_i)\right\|
 =\left\|\sum_i B_i\otimes\lambda_{s_i}\right\|_{\min}.
\]
We set \(V_i^{(k)}=\pi_k(s_i)\in M_k\) and \(V^{(k)}=(V_1^{(k)},\ldots,V_n^{(k)})\).
By symmetry of the minimal tensor product and Proposition~1.1(2) in~\cite{hp},
\[
 \left\|\sum_i B_i\otimes\lambda_{s_i}\right\|_{\min}
 =\left\|\sum_i\lambda_{s_i}\otimes B_i\right\|_{\min}
 \le2\|(B_i)\|_{R\cap C}\le2.
\]
Hence \(\|\sum_i B_i\otimes V_i^{(k)}\|\le3\) for all sufficiently large \(k\).

For such a \(k\), we set \(N=dk\) and \(U_i=W_i\otimes V_i^{(k)}\).
Then the \(U_i\) are unitaries in \(M_N\) and
\[
 \left\|\sum_i x_i\otimes U_i\right\|
 =\left\|\sum_i B_i\otimes V_i^{(k)}\right\|\le3.
\]
Since \(w(U)=w(W)\otimes w(V^{(k)})\) for every reduced word \(w\), we have
\[
 \tr_N(w(U))=\tr_d(w(W))\tr_k(w(V^{(k)}))=0\qquad(1\le |w|\le r).\qedhere
\]
\end{proof}

A subset \(F\subseteq\Gamma\) is symmetric if \(F^{-1}=F\).
A symmetric stochastic matrix \(P\) on a finite set \(Y\) is a symmetric matrix with nonnegative entries and row sums equal to one.

For a discrete set \(Y\) we denote the standard orthonormal basis of \(\ell^2(Y)\) by \((\delta_x)_{x\in Y}\).
For \(T\in\Bop(\ell^2(Y))\) we write \(T_{st}=T(s,t)=(T\delta_t)(s)\).
In particular, we write \(P^j(y,x)\) for the \((y,x)\)-entry of the \(j\)-th power of \(P\).
For \(J\subseteq Y\) we identify \(\ell^2(J)\) with a subspace of \(\ell^2(Y)\) by extension by zero and denote the compression of \(T\) to this subspace by \(T_J\).

\begin{lem}\label{lem:transition}
If \(\Gamma\) is nonexact, there is a finite symmetric set \(F\subseteq\Gamma\) with the following property.
For every integer \(n\ge1\) there exist a nonempty finite set \(Y_n\subseteq\Gamma\) and a symmetric stochastic matrix \(P_n\) on \(Y_n\) such that \(P_n(y,x)=0\) whenever \(yx^{-1}\notin F\) and
\begin{equation}\label{eq:transition}
 P_n^j(y,x)\le128^{-j}\qquad (x,y\in Y_n,\ 1\le j\le n).
\end{equation}
\end{lem}
\begin{proof}
The reduced group \(C^*\)-algebras of the finitely generated subgroups of \(\Gamma\) form a directed family whose union contains the group algebra \(\mathbb C[\Gamma]\) and is dense in \(C_r^*(\Gamma)\).
Since exactness passes to inductive limits of inclusions, \(\Gamma\) has a finitely generated nonexact subgroup \(H\).

We write \(\ell\) for word length with respect to a finite symmetric generating set of \(H\) and put \(d_H(s,t)=\ell(st^{-1})\).
For this right-invariant metric, balls of any fixed radius have the same finite cardinality.
Since \(H\) is nonexact, \((H,d_H)\) fails Yu's property~A by Theorem~4.3.9 in~\cite{willett} and hence the operator norm localization property by Theorem~2.7 in~\cite{sako}.
An operator on \(\ell^2(H)\) has propagation at most \(R\) if its matrix entries vanish at distances greater than \(R\).
By the contrapositive of Lemma~2.6 in~\cite{sako} with \(c=1/8\), there is an \(R>0\) such that for each integer \(k\ge1\) we can choose a norm-one operator \(a\) on \(\ell^2(H)\) of propagation at most \(R\) satisfying
\[
 \|af\|\le\tfrac18\|f\|\qquad\text{whenever}\quad
 \operatorname{diam}(\operatorname{supp}f)\le4kR.
\]

We take \(F_0\) to be the closed ball of radius \(2R\) about \(e\) and put \(d=|F_0|\).
We write \(F_0^0=\{e\}\) and \(F_0^i=\{s_1\cdots s_i:s_1,\ldots,s_i\in F_0\}\) for \(i\ge1\).
For fixed \(k\), we use \(\|a\|=1\) and density to choose a finitely supported unit vector \(\xi\) with \(\|a\xi\|^2>1/2\).
For \(\Omega=\operatorname{supp}\xi\) we have
\(\|(a^*a)_\Omega\|\ge\langle(a^*a)_\Omega\xi,\xi\rangle=\|a\xi\|^2>1/2\).
Thus \(T=(a^*a)_\Omega/\|(a^*a)_\Omega\|\) is positive of norm one.
For \(s,t\in\Omega\) with \(st^{-1}\notin F_0\) we have \(d_H(s,t)>2R\), so \(a\delta_s\) and \(a\delta_t\) have disjoint supports.
Hence \((a^*a)_{st}=\langle a\delta_t,a\delta_s\rangle=0\) and \(T_{st}=0\).
By right invariance and subadditivity of word length, \(F_0^kx\) lies in the ball of radius \(2kR\) about \(x\in H\).
If \(z\in\ell^2(\Omega)\) is supported in \(F_0^kx\), its support has diameter at most \(4kR\). Extending \(z\) by zero to \(H\), we obtain
\begin{equation}\label{eq:local-form}
 \langle Tz,z\rangle=\frac{\|az\|^2}{\|(a^*a)_\Omega\|}
 \le 2\left(\tfrac18\right)^2\|z\|^2\le\tfrac1{16}\|z\|^2.
\end{equation}

Each row of \(T\) has at most \(d\) nonzero entries since \(st^{-1}\in F_0\) implies \(t\in F_0s\).
By self-adjointness and Cauchy--Schwarz,
\[
 \max_t\sum_s|T_{st}|=\max_s\sum_t|T_{st}|
 \le\sqrt d\,\max_s\|T^*\delta_s\|\le\sqrt d.
\]
We put \(L=8d+1\) and write \(w_s=w(s)\) for vector coordinates.
Since \(\|T\|=1\), we may apply Lemma~1 of~\cite{lev} with \(K=\sqrt d\). After normalization we obtain a vector \(v\in\ell^2(\Omega)\) with
\[
 \|v\|_\infty=1,\qquad \|Tv\|>\tfrac12\|v\|,\qquad
 |v_s|\ge L^{-1}\quad(s\in\operatorname{supp}v).
\]
For \(w\in\ell^2(\Omega)\), we set \(Q(w)=\langle(T-\tfrac14 I)w,w\rangle\).
Since \(T^2\le T\), we have \(Q(v)\ge\|Tv\|^2-\|v\|^2/4>0\).
We choose \(Y\subseteq\operatorname{supp}v\) maximizing \(Q(\mathbf1_Yv)\), where \(\mathbf1_Y\) is the indicator of \(Y\).
Then \(u=\mathbf1_Yv\) satisfies \(Q(u)\ge Q(v)>0\), so \(Y\ne\varnothing\).
For \(s\in Y\) we have \(\mathbf1_{Y\setminus\{s\}}v=u-u_s\delta_s\). By the maximality of \(Q(u)\),
\[
 \begin{aligned}
 0\le Q(u)-Q(u-u_s\delta_s)
 &=2\operatorname{Re}\langle(T-\tfrac14 I)u,u_s\delta_s\rangle
   -(T_{ss}-\tfrac14)|u_s|^2\\
 &=2\operatorname{Re}\big((Tu)_s\overline{u_s}\big)-(T_{ss}+\tfrac14)|u_s|^2 .
 \end{aligned}
\]
It follows that \(\operatorname{Re}((Tu)_s\overline{u_s})\ge|u_s|^2/8\), since \(T_{ss}\ge0\).

We define a symmetric matrix \(P\) on \(Y\) by
\[
 P_{st}=\begin{cases}
 1/(2d)&\text{if }st^{-1}\in F_0,\\
 0&\text{otherwise}
 \end{cases}
 \quad(s\ne t),\qquad P_{ss}=1-\sum_{t\ne s}P_{st}.
\]
Since \(F_0\) is symmetric and contains \(e\), each row has at most \(d-1\) nonzero off-diagonal entries.
Thus \(P_{ss}\ge1-(d-1)/(2d)>1/2\), so both \(P\) and \(2P-I\) are symmetric stochastic matrices.
By the Schur test, \(\|2P-I\|\le1\) and hence \(0\le P\le I\).

For \(x\in Y\) we put \(J_x=Y\cap F_0^kx\) and extend each real-valued \(f\in\ell^2(J_x)\) by zero to \(\Omega\).
We multiply \(\operatorname{Re}((Tu)_s\overline{u_s})\ge |u_s|^2/8\) by \(f_s^2\) and sum over \(s\in Y\) to obtain \(\operatorname{Re}\langle Tu,f^2u\rangle\ge\|fu\|^2/8\).
Since \(fu\) is supported in \(J_x\), it follows from \eqref{eq:local-form} that \(\langle T(fu),fu\rangle\le\|fu\|^2/16\). Subtracting and using \(|u_s|\ge L^{-1}\) on \(Y\), we obtain
\[
 \begin{aligned}
 \frac{\|f\|^2}{16L^2}
 &\le\frac{\|fu\|^2}{16}\le\operatorname{Re}\langle Tu,f^2u\rangle-\langle T(fu),fu\rangle\\
 &=\sum_{s,t\in Y}\operatorname{Re}(T_{st}u_t\overline{u_s})(f_s^2-f_sf_t)\\
 &=\frac12\sum_{s,t\in Y}\operatorname{Re}(T_{st}u_t\overline{u_s})(f_s-f_t)^2
 \le 2d\langle(I-P)f,f\rangle .
 \end{aligned}
\]
The second equality follows by interchanging \(s,t\) and averaging, since \(T=T^*\).
For \(s\ne t\) we have \(|T_{st}u_t\overline{u_s}|\le2dP_{st}\) because \(T_{st}=0\) when \(st^{-1}\notin F_0\) and \(\|T\|,\|u\|_\infty\le1\).
The last inequality now follows from
\(\tfrac12\sum_{s,t\in Y}P_{st}(f_s-f_t)^2=\langle(I-P)f,f\rangle\).
Thus \(\langle P_{J_x}f,f\rangle\le\rho\|f\|^2\) with \(\rho=1-1/(32dL^2)<1\). This constant is independent of \(k\) since \(d\) and \(L\) depend only on \(F_0\).
Since \(P_{J_x}\) is positive with a real orthonormal eigenbasis, \(\|P_{J_x}\|\le\rho\).

Since \(P(y,x)=0\) whenever \(yx^{-1}\notin F_0\) and \(e\in F_0\), we have
\[
 \operatorname{supp}(P^i\delta_x)\subseteq Y\cap F_0^ix\subseteq J_x
 \qquad(0\le i\le k).
\]
The projection onto \(\ell^2(J_x)\) fixes all these vectors, so \(P_{J_x}(P^i\delta_x)=P^{i+1}\delta_x\) for \(i<k\).
Thus \(P^i\delta_x=(P_{J_x})^i\delta_x\) by induction and \(\|P^i\delta_x\|\le\rho^i\) for \(0\le i\le k\).

We fix an integer \(r\ge1\) with \(\rho^r\le1/128\) and put \(F=F_0^r\), a finite symmetric set.
For each \(n\ge1\) we take \(k=rn\) and set \(Y_n=Y\) and \(P_n=P^r\).
Then \(P_n\) is symmetric and stochastic with \(\operatorname{supp}(P_n\delta_x)\subseteq F_0^rx=Fx\).
For \(1\le j\le n\) we have \(rj\le k\), so
\[
 P_n^j(y,x)=P^{rj}(y,x)\le\|P^{rj}\delta_x\|\le\rho^{rj}\le128^{-j}.\qedhere
\]
\end{proof}

\Needspace{10\baselineskip}
For a nonexact group \(\Gamma\) we take \(F,Y_n,P_n\) as in Lemma~\ref{lem:transition}.
We put \(N_n=|Y_n|\) and identify \(M_{N_n}\) with \(\Bop(\ell^2(Y_n))\).
For \(g\in F\) we define \(A_{g,n}\in M_{N_n}\) by
\[
 A_{g,n}(y,x)=\mathbf1_{\{y=gx\}}\sqrt{P_n(y,x)}\qquad(x,y\in Y_n).
\]
Each row and column of \(A_{g,n}\) has at most one nonzero entry.
Thus \(A_{g,n}^*A_{g,n}\) and \(A_{g,n}A_{g,n}^*\) are diagonal.
If \(P_n(y,x)\ne0\), then \(g=yx^{-1}\) belongs to \(F\) and is the unique index for which \(A_{g,n}(y,x)\ne0\).
Thus \(\sum_{g\in F}|A_{g,n}(y,x)|^2=P_n(y,x)\).
Since \(P_n\) is symmetric and stochastic, both its column sums and its row sums are one. Hence
\[
 \sum_{g\in F}A_{g,n}^*A_{g,n}
 =\operatorname{diag}_{x\in Y_n}\Bigl(\sum_y P_n(y,x)\Bigr)=I,\qquad
 \sum_{g\in F}A_{g,n}A_{g,n}^*
 =\operatorname{diag}_{y\in Y_n}\Bigl(\sum_x P_n(y,x)\Bigr)=I.
\]
We take a set \(S=\{s_g:g\in F\}\) of free generators.
Applying Lemma~\ref{lem:shifts} to \((A_{g,n})_{g\in F}\) with \(r=n\), we obtain unitaries \(V_{g,n}\in M_{m_n}\).
The representation \(V_n\) of \(\Free(S)\) determined by \(V_n(s_g)=V_{g,n}\) satisfies
\begin{equation}\label{eq:matrix-lift}
 \left\|\sum_{g\in F} A_{g,n}\otimes V_{g,n}\right\|\le3,\qquad
 \tr_{m_n}(V_n(w))=0\quad(1\le |w|\le n).
\end{equation}

We denote the Schur product of matrices by \(B\circ C\), so that \((B\circ C)(y,x)=B(y,x)C(y,x)\).
In particular, \(P_n=\sum_{g\in F}A_{g,n}\circ A_{g,n}\).
We consider the tracial ultraproducts
\[
 \mathcal M=\prod_\omega M_{N_n},\qquad
 \mathcal N=\prod_\omega(M_{N_n}\otimes M_{m_n})
\]
with canonical traces \(\tau\) and \(\tau_{\mathcal N}\), respectively.
The formula \([B_n]_\omega\circ[C_n]_\omega=[B_n\circ C_n]_\omega\) defines a product on \(\mathcal M\).
Indeed, \(B\circ C\) is the compression of \(B\otimes C\) under the isometry \(\delta_x\mapsto\delta_x\otimes\delta_x\), so \(\|B\circ C\|\le\|B\|\|C\|\).
Since \(|C(y,x)|\le\|C\|\), we have \(\|B\circ C\|_2\le\|B\|_2\|C\|\).
Similarly, \(\|B\circ C\|_2\le\|B\|\|C\|_2\). Thus the product is independent of the representatives.

We identify \(\mathcal M\) with its image in \(\mathcal N\) under \([B_n]_\omega\mapsto[B_n\otimes I_{m_n}]_\omega\) and put
\[
 a_g=[A_{g,n}]_\omega,\qquad v_w=[I_{N_n}\otimes V_n(w)]_\omega
 \quad(g\in F,\ w\in\Free(S)).
\]
We write \(\mathcal P=W^*(\mathcal M,v_w:w\in\Free(S))\) for the von Neumann subalgebra of \(\mathcal N\) generated by \(\mathcal M\) and the \(v_w\).
Since the unitaries \(v_w\) commute with \(\mathcal M\) and \(v_u^*v_w=v_{u^{-1}w}\), the finite sums \(\sum_w B_wv_w\) with \(B_w\in\mathcal M\) form a weakly dense unital \(*\)-subalgebra \(\mathcal A\) of \(\mathcal P\).
For \(B=[B_n]_\omega\in\mathcal M\) and \(w\ne e\),
\[
 \tau_{\mathcal N}(Bv_w)=\lim_{n\to\omega}\tr_{N_n}(B_n)\tr_{m_n}(V_n(w))=0
\]
by \eqref{eq:matrix-lift} for \(n\ge |w|\).
Thus \(\tau_{\mathcal N}((B_uv_u)^*B_wv_w)=0\) for \(u\ne w\).
Since each \(v_w\) is unitary, \(\|B_wv_w\|_2=\|B_w\|_2\). Hence
\begin{equation}\label{eq:orthogonal}
 \Big\|\sum_w B_wv_w\Big\|_2^2=\sum_w\|B_w\|_2^2.
\end{equation}
In particular, the coefficients \(B_w\) are unique.

For \(g\in F\) we set \(T_{s_g,n}=4A_{g,n}\).
Since \(A_{g,n}^*A_{g,n}\) is diagonal with entries at most \(1/128\) by \eqref{eq:transition}, we have \(\|T_{s_g,n}\|\le4/\sqrt{128}<1\).
For each \(n\), we define \(T_{w,n}\) for reduced words \(w\in\Free(S)\) by the convention preceding \eqref{eq:pd}, using the contractions \(T_{s_g,n}\) above.
We define a linear map \(\Phi:\mathcal A\to\mathcal M\) by
\[
 \Phi\Big(\sum_w[B_{w,n}]_\omega v_w\Big)
 =\Big[\sum_w B_{w,n}\circ T_{w,n}\Big]_\omega .
\]
The Schur product estimates above show that this formula is independent of the representatives.
Since \(T_{e,n}=I\) and \(I\circ I=I\), the map is unital.

\begin{lem}\label{lem:schur}
The map \(\Phi\) extends to a normal ucp map from \(\mathcal P\) to \(\mathcal M\) satisfying
\[
 \Phi(a_gv_{s_g})=4(a_g\circ a_g)\qquad(g\in F).
\]
\end{lem}
\begin{proof}
The formula on \(a_gv_{s_g}\) follows from \(T_{s_g,n}=4A_{g,n}\).
For \(x_i=[B_{i,n}]_\omega v_{w_i}\), \(1\le i\le k\), the matrix \([\Phi(x_i^*x_j)]_{i,j}\) is represented by
\[
 [B_{i,n}^*B_{j,n}]_{i,j}\circ[T_{w_i^{-1}w_j,n}]_{i,j}\ \in M_{kN_n}.
\]
The first factor is a Gram matrix and the second is positive by \eqref{eq:pd}.
Their Schur product is therefore positive.
We write \(\Phi_m=\id_{M_m}\otimes\Phi\).
Every row \(Y\in M_{1,m}(\mathcal A)\) has the form \(Y=[x_1\ \cdots\ x_k]C\) for such monomials and a scalar matrix \(C\in M_{k,m}(\CC)\).
Thus \(\Phi_m(Y^*Y)=C^*[\Phi(x_i^*x_j)]_{i,j}C\ge0\).
On summing over the rows of \(X\in M_m(\mathcal A)\), we obtain \(\Phi_m(X^*X)\ge0\).

For \(x,y\in Y_n\), we have by symmetry of \(P_n\)
\[
 \sum_{t\in S\cup S^{-1}}|T_{t,n}(y,x)|^2
 =16P_n(y,x)+16P_n(x,y)=32P_n(y,x).
\]
Each factor \(T_{t,n}\) has at most one nonzero entry in each row.
Hence at most one term contributes to any entry of a product, so taking squared moduli entrywise commutes with forming these products.
Summing first over reduced words and then allowing all strings of \(j\) letters, we obtain for \(1\le j\le n\)
\[
 \sum_{|w|=j}|T_{w,n}(y,x)|^2
 \le\sum_{t_1,\ldots,t_j\in S\cup S^{-1}}
 |(T_{t_1,n}\cdots T_{t_j,n})(y,x)|^2
 =(32P_n)^j(y,x)\le4^{-j}
\]
by \eqref{eq:transition}.
Including the empty word, we have \(\sum_{|w|\le n}|T_{w,n}(y,x)|^2\le 1+\sum_{j\ge1}4^{-j}=4/3\).
For \(X=\sum_w[B_{w,n}]_\omega v_w\in\mathcal A\) and \(n\) at least the length of every word in the sum, we have by Cauchy--Schwarz
\[
 \left|\sum_w B_{w,n}(y,x)T_{w,n}(y,x)\right|^2
 \le\tfrac43\sum_w|B_{w,n}(y,x)|^2.
\]
Summing over \(x,y\), dividing by \(N_n\) and taking the ultralimit, we obtain
\[
 \|\Phi(X)\|_2^2\le\tfrac43\lim_{n\to\omega}\sum_w\|B_{w,n}\|_2^2
 =\tfrac43\|X\|_2^2
\]
by \eqref{eq:orthogonal}.
Since \(\mathcal A\) is dense in \(L^2(\mathcal P)\), \(\Phi\) extends to a bounded map \(L^2(\mathcal P)\to L^2(\mathcal M)\).
The same bound holds for \(\Phi_m\) since \(\|[x_{ij}]\|_2^2=m^{-1}\sum_{i,j}\|x_{ij}\|_2^2\).

We apply the \(L^2\)-approximation argument in Section~\ref{sec:prelim} to the weakly dense unital \(*\)-subalgebra \(\mathcal A\) of \(\mathcal P\). For \(0\le b\le I\) in \(M_m(\mathcal P)\), both \(b\) and \(I-b\) are therefore \(L^2\)-limits of squares \(X^*X\) with \(X\in M_m(\mathcal A)\).
Thus \(z=\Phi_m(b)\) and \(I-z\) belong to the \(L^2\)-closure of the positive cone of \(M_m(\mathcal M)\).
To see that \(z\) is bounded, we take positive matrices \(z_j\) in this algebra converging to \(z\) in \(L^2\) and put \(c_j=(z_j-I)_+\).
Since \(\langle I-z,c_j\rangle\ge0\),
\[
 \|c_j\|_2^2=\langle z_j-I,c_j\rangle
 \le\langle z_j-z,c_j\rangle\le\|z_j-z\|_2\|c_j\|_2.
\]
Hence the positive contractions \(z_j-c_j\) converge to \(z\) in \(L^2\).
By ultraweak compactness they have a cluster point in the positive unit ball of \(M_m(\mathcal M)\).
Its trace pairings with all elements of \(M_m(\mathcal M)\) agree with those of \(z\), so it equals \(z\).
Thus \(\Phi\) maps \(\mathcal P\) into \(\mathcal M\) and is completely positive.
If \(0\le b_\alpha\uparrow b\) in \(\mathcal P\), then \(b_\alpha\to b\) in \(L^2\) by normality of the trace.
The increasing net \(\Phi(b_\alpha)\) therefore converges in \(L^2\) to \(\Phi(b)\) and also to its supremum.
Hence \(\Phi\) is normal.
\end{proof}

\begin{thm}\label{thm:group-exact}
For every discrete group \(\Gamma\), \(C_r^*(\Gamma)\) is exact whenever it has the LLP.
\end{thm}
\begin{proof}
We assume that \(\Gamma\) is nonexact and use the notation above.
We set
\[
 H=\bigoplus_{n\ge1}\bigl(\ell^2(Y_n)\otimes\CC^{m_n}\bigr),\qquad
 R_g=\bigoplus_{n\ge1}(A_{g,n}\otimes V_{g,n})\quad(g\in F).
\]
Each \(R_g\) is a contraction since \(\|A_{g,n}\|\le1\) and \(V_{g,n}\) is unitary.
We consider \(z=\sum_{g\in F}\lambda_g\otimes\overline{R_g}\) in \(C_r^*(\Gamma)\odot\Bop(\overline H)\).
On the \(n\)-th summand of \(\ell^2(\Gamma)\otimes\overline H\) we define a unitary \(U_n\) by
\[
 U_n(\xi\otimes\overline{\delta_x\otimes v})
 =\lambda_x\xi\otimes\overline{\delta_x\otimes v}
 \qquad(x\in Y_n,\ \xi\in\ell^2(\Gamma),\ v\in\CC^{m_n}).
\]
Whenever \(A_{g,n}(y,x)\ne0\), we have \(y=gx\) and hence \(\lambda_y^*\lambda_g\lambda_x=I\).
Comparing the \((y,x)\)-blocks, we see that
\[
 U_n^*\left(\sum_{g\in F}\lambda_g\otimes\overline{A_{g,n}\otimes V_{g,n}}\right)U_n
 =I\otimes\overline{\sum_{g\in F} A_{g,n}\otimes V_{g,n}} .
\]
By \eqref{eq:matrix-lift}, the restriction to each summand has norm at most \(3\). Taking the supremum over \(n\), we obtain \(\|z\|_{\min}\le3\).

For the maximal norm we adapt the trace pairing in the proof of Lemma~13 in~\cite{op}.
For \(Y\in\Bop(H)\) we denote its compression to the \(n\)-th summand by \(Y_{nn}\).
The ucp map \(q:\Bop(H)\to\mathcal N\) given by \(q(Y)=[Y_{nn}]_\omega\) sends \(R_g\) to \(a_gv_{s_g}\in\mathcal P\).
Let \(E_{\mathcal P}:\mathcal N\to\mathcal P\) be the trace-preserving conditional expectation and let \(\Phi\) be the map in Lemma~\ref{lem:schur}. Then \(\eta=\Phi\circ E_{\mathcal P}\circ q:\Bop(H)\to\mathcal M\) is ucp and
\[
 \eta(R_g)=4(a_g\circ a_g).
\]
Similarly, the compressions to \(\ell^2(Y_n)\subseteq\ell^2(\Gamma)\) define a ucp map
\(\psi:C_r^*(\Gamma)\to\mathcal M\), \(\psi(X)=[X_{Y_n}]_\omega\).

The formula
\[
 \varphi(X\otimes\overline Y)=\tau\big(\psi(X)\eta(Y)^*\big)
 \qquad(X\in C_r^*(\Gamma),\ Y\in\Bop(H))
\]
defines a state on \(C_r^*(\Gamma)\maxT\Bop(\overline H)\).
Indeed, \(\overline Y\mapsto(\eta(Y)^*)^{\mathrm{op}}\) is ucp into the opposite algebra \(\mathcal M^{\mathrm{op}}\), since it is the conjugate map of \(\eta\) followed by the canonical \(*\)-isomorphism \(\overline{\mathcal M}\to\mathcal M^{\mathrm{op}}\).
By Corollary~4.18 in~\cite{pisier-tensor}, its tensor product with \(\psi\) is ucp for the maximal tensor norm.
Left and right multiplication on \(L^2(\mathcal M,\tau)\) commute and thus represent \(\mathcal M\maxT\mathcal M^{\mathrm{op}}\).
In this representation the vector state at \(1\) sends \(b\otimes c^{\mathrm{op}}\) to \(\tau(bc)\). Its composition with the tensor product map is \(\varphi\).

We write \(L_{g,n}=(\lambda_g)_{Y_n}\), so that \(\psi(\lambda_g)=[L_{g,n}]_\omega\).
Since \(L_{g,n}(y,x)=\mathbf1_{\{y=gx\}}\), the only contributing index at a nonzero entry of \(P_n\) is \(g=yx^{-1}\).
Thus \(\sum_{g\in F}L_{g,n}(y,x)A_{g,n}(y,x)^2=P_n(y,x)\).
Expanding the normalized trace and using the row sums of \(P_n\), we get
\[
 \begin{aligned}
 \varphi(z)
 &=4\lim_{n\to\omega}\sum_{g\in F}
 \tr_{N_n}\bigl(L_{g,n}(A_{g,n}\circ A_{g,n})^*\bigr)\\
 &=4\lim_{n\to\omega}\frac1{N_n}\sum_{x,y\in Y_n}\sum_{g\in F}L_{g,n}(y,x)A_{g,n}(y,x)^2\\
 &=4\lim_{n\to\omega}\frac1{N_n}\sum_{x,y\in Y_n}P_n(y,x)=4.
 \end{aligned}
\]
Hence \(\|z\|_{\min}\le3<4\le\|z\|_{\max}\).
Since \(\overline H\) is separable and infinite-dimensional, the tensor norm characterization of the LLP in the introduction shows that \(C_r^*(\Gamma)\) fails the LLP.
\end{proof}

\Needspace{9\baselineskip}
\begin{thm}\label{thm:group}
For every discrete group \(\Gamma\), \(C_r^*(\Gamma)\) has the LLP if and only if \(\Gamma\) is amenable.
\end{thm}
\begin{proof}
By Theorem~\ref{thm:group-exact}, the LLP for \(C_r^*(\Gamma)\) implies exactness.
It follows from Theorem~\ref{thm:nuclear} that \(C_r^*(\Gamma)\) has the LLP if and only if it is nuclear.
By Theorem~4.2 of Lance~\cite{lance}, \(C_r^*(\Gamma)\) is nuclear if and only if \(\Gamma\) is amenable.
\end{proof}

\Needspace{7\baselineskip}
\begin{cor}\label{cor:group}
For every discrete group \(\Gamma\), \(C_r^*(\Gamma)\) has the LLP if and only if it has the WEP.
\end{cor}
\begin{proof}
If \(C_r^*(\Gamma)\) has the LLP, then it is exact by Theorem~\ref{thm:group-exact} and hence nuclear by Theorem~\ref{thm:nuclear}. It therefore has the WEP.
Conversely, if \(C_r^*(\Gamma)\) has the WEP, then \(\Gamma\) is amenable by the proof of Theorem~4.2 in~\cite{lance}.
Thus \(C_r^*(\Gamma)\) has the LLP by Theorem~\ref{thm:group}.
\end{proof}

\Needspace{5\baselineskip}
\begin{rem}\label{rem:roydor}
Theorem~A of Roydor's recent arXiv preprint~\cite{roydor} states
that a discrete group \(\Gamma\) is exact if and only if
\(C_r^*(\Gamma)\) locally embeds into \(C^*(\Free_\infty)\)
as an operator space.
Since every \(C^*\)-algebra with the LLP admits such a local
embedding (Remark~3.6 in~\cite{pisier-llp}), this characterization
would yield Theorem~\ref{thm:group-exact} immediately.
As we have not yet independently verified Roydor's proof,
we retain our original proof of Theorem~\ref{thm:group-exact}
in the present version of the paper.
\end{rem}

\smallskip
\noindent\textbf{AI Use Statement.}
We acknowledge the use of OpenAI's ChatGPT to assist in exploring the mathematical ideas underlying certain results of this paper, particularly in Lemma~\ref{lem:transition} and Lemma~\ref{lem:schur}. All mathematical arguments have been independently verified and, where necessary, revised by the authors, who take full responsibility for the content and correctness of the final manuscript.

\Needspace{4\baselineskip}

\vspace{\baselineskip}
\begingroup
\footnotesize
\noindent
\begin{tabular*}{\linewidth}{@{}l@{\extracolsep{\fill}}l@{}}
Yafei Zhao & Zhe Dong\\
Department of Mathematics & School of Mathematical Sciences\\
Zhejiang International Studies University & Zhejiang University\\
Hangzhou 310023, China & Hangzhou 310027, China\\
E-mail address: \href{mailto:yfzhao@zisu.edu.cn}{yfzhao@zisu.edu.cn} &
E-mail address: \href{mailto:dongzhe@zju.edu.cn}{dongzhe@zju.edu.cn}\\
& Corresponding author.\\[0.45ex]
Jicheng Tao & \\
Department of Mathematics & \\
China Jiliang University & \\
Hangzhou 310018, China & \\
E-mail address: \href{mailto:taojc@cjlu.edu.cn}{taojc@cjlu.edu.cn} &
\end{tabular*}
\endgroup

\end{document}